\documentclass[12pt,reqno]{amsart}

\usepackage[T1]{fontenc}
\usepackage[utf8]{inputenc}
\usepackage{lmodern}
\usepackage{microtype}
\usepackage{mathtools}
\usepackage{amssymb}
\usepackage{tikz-cd}
\usepackage{enumitem}
\usepackage{xcolor}
\usepackage{cite}
\usepackage[colorlinks=true,
  linkcolor=blue!55!black,
  citecolor=green!40!black,
  urlcolor=blue!60!black]{hyperref}

\newtheorem{theorem}{Theorem}[section]
\newtheorem{proposition}[theorem]{Proposition}
\newtheorem{lemma}[theorem]{Lemma}
\newtheorem{corollary}[theorem]{Corollary}
\theoremstyle{definition}
\newtheorem{definition}[theorem]{Definition}
\newtheorem{example}[theorem]{Example}
\newtheorem{remark}[theorem]{Remark}

\newcommand{\Grp}{\mathbf{Grp}}
\newcommand{\id}{\mathrm{id}}

\newcommand{\Dbl}{\operatorname{Dbl}}
\newcommand{\pii}{\pi_{1}}

\title[Strong amalgamation and gluings]
{Strong amalgamation, Bass--Serre trees, and surfaces}

\author{Fernando Lucatelli Nunes}
\address{CMUC, Department of Mathematics, University of Coimbra, 3000-143
Coimbra, Portugal}
\email{fln@uc.pt}

\author{Jo\~ao Nogueira}
\address{CMUC, Department of Mathematics, University of Coimbra, 3000-143
Coimbra, Portugal}
\email{nogueira@mat.uc.pt}

\author{Rui Prezado}
\address{CMUC, Department of Mathematics, University of Coimbra, 3000-143
Coimbra, Portugal}
\email{ruiprezado@mat.uc.pt}


\begin{document}
\raggedbottom
\baselineskip=17pt

\begin{abstract}
Injective maps on the pieces of a gluing need not induce an injective map on
the glued objects: incidence data may collapse.  We isolate a local condition
which prevents this phenomenon.  For a componentwise injective morphism of
spans of group injections from $B_1\leftarrow A\rightarrow B_2$ to
$W_1\leftarrow V\rightarrow W_2$, the induced homomorphism $B_1\ast_A B_2\to
W_1\ast_V W_2$ is injective when both incidence squares are pullbacks.
Equivalently, no source vertex element lands accidentally in the target edge
group, and the maps on incident cosets are injective.  Tholen's criterion
explains the strong intersection property inside one group pushout, while
Bass--Serre trees supply the comparison between two pushouts.  We also prove
an abstract comparison theorem: in an adhesive category, a cartesian morphism
between spans of monomorphisms induces a monomorphism between their pushouts.
This separates strong amalgamation from the stronger Van Kampen descent
condition.  We define graphs of groups, including HNN-extensions, from first
principles, extend the group argument to graphs of spaces, and derive a gluing
criterion for immersed surfaces in split $3$-manifolds.  Examples include
doubles, torus gluings, graph manifolds, satellite knot exteriors, quivers,
and simplicial sets.  
\end{abstract}

\maketitle

\section{Introduction}

Many important local-to-global arguments rely on the following guideline:
injective maps on pieces should remain injective after the pieces are glued.
Naturally, this is true only when the maps also preserve the intersection data
of the pieces. While elementary, this point is easy to miss, particularly so
when a geometric gluing is translated into fundamental groups.

Throughout, $\pi_1(X,x)$ denotes the fundamental group of a based space
$(X,x)$.  When the base point and the connecting paths have been fixed and are
irrelevant to the argument, we write simply $\pi_1(X)$. A continuous map \( f
\colon X \to Y \) is called \emph{$\pi_1$-injective}, or \emph{injective on
fundamental groups}, when the induced homomorphism $\pi_1(f) \colon \pi_1(X)
\to \pi_1(Y) $ is injective.  The symbol $B_1\ast_A B_2$ denotes the
\emph{free product with amalgamation}: it is the pushout of two homomorphisms
$A \to B_1$ and $A \to B_2$ in the category of groups.  Concretely, it
is obtained from the free product $B_1\ast B_2$ by imposing the relations
which identify the images of every element of $A$.

Consider, for example, a $3$-manifold split along a two-sided separating
surface as $M=P_1\cup_F P_2$.  Suppose that a surface is similarly split along
a curve, written as $S=S_1\cup_C S_2$, and that a map $f\colon S\to M$ sends
$S_i$ to $P_i$ and $C$ to $F$.  If the relevant inclusions are \( \pi_1
\)-injective, then van Kampen's theorem gives
\begin{equation}
  \label{eq:intro-vankampen}
  \pi_1(S)\cong\pi_1(S_1)\ast_{\pi_1(C)}\pi_1(S_2),
  \qquad
  \pi_1(M)\cong\pi_1(P_1)\ast_{\pi_1(F)}\pi_1(P_2).
\end{equation}

Even when every map appearing in the first span is injective into the
corresponding group in the second span, a reduced word on the left of
\eqref{eq:intro-vankampen} may cease to be reduced on the right: a letter
outside $\pi_1(C)$ may be sent into $\pi_1(F)$.  The condition which prevents
this collapse is
\begin{equation}
  \label{eq:intro-intersection}
  f_{i*}(\pii(S_i))\cap \pii(F)=f_{*}(\pii(C))
  \qquad\text{inside }\pii(P_i),
\end{equation}
with the usual identifications determined by the chosen paths.  Categorically,
the relevant square of monomorphisms must be a pullback.  Combinatorially, the
corresponding map of cosets must be injective.  Geometrically, the induced
map of Bass--Serre trees must not fold two directions together.

Our main algebraic result is the following.  It is stated here in subgroup
notation; the invariant formulation appears as Theorem~\ref{thm:main-amalgam}.

\begin{theorem}[Injective gluing criterion]\label{thm:intro-main}
  Let \( A \leq B_i \), \( V \leq W_i \), \( A \leq V \) and \( B_i \leq W_i
  \) be subgroup inclusions for \( i=1,2 \). If \( A = V \cap B_i \) for \( i=
  1,2 \), then the induced homomorphism
  \begin{equation}
    \label{eq:intro-map}
    B_1\ast_A B_2\longrightarrow W_1\ast_V W_2
  \end{equation}
  is injective.
\end{theorem}
Categorically, the intersections \( A = B_i \cap V \) correspond to pullback
conditions, hence the above result does not depend on the choice of subgroup
representatives.  It is also equivalent to the injectivity of the induced
coset maps $B_i/A\to W_i/V$.

The group-theoretic proof has two complementary ingredients: Ringel isolated
the intersection property of amalgamations \cite{Ringel1972}, and Tholen
proved that a cocomplete category with amalgamations has strong amalgamations
precisely when all of its monomorphisms are regular
\cite[Corollary~2(II)]{Tholen1982}; see also the systematic account of Kiss,
M\'arki, Pr\"ohle, and Tholen \cite{KMPT1983}.  Every monomorphism of groups
is regular, and the pushouts of groups are amalgams; consequently, Tholen's
theorem shows that a pushout of injective group homomorphisms is a
\emph{strong} amalgamation: the intersection of the images is precisely the
original subgroup. The second ingredient is Bass--Serre theory; the pullback
hypothesis makes the induced map of trees locally injective, hence globally
injective.

Between these two ingredients lies a categorical distinction which is easy to
overlook.  Strong amalgamation controls how the two pieces intersect
\emph{inside one pushout}; this property by itself does not impose any
conditions on the comparison between two such pushouts.  We show that the Van
Kampen condition suffices to show that this comparison morphism is a
monomorphism; more specifically, we prove that every adhesive category
satisfies this injective-gluing property and explain it for sets, directed
graphs, and simplicial sets.

For the category of groups, the resulting theorem is a classical consequence
of normal forms, and its graph-of-groups version is the familiar no-fold
criterion; compare Bass's covering theory \cite{Bass1993} and Wilton's local
essentiality criterion \cite[Proposition~1.7]{Wilton2018}.  The central
contribution is the identification of Tholen's intersection property and the
Bass--Serre no-fold condition as two descriptions of the same local datum,
together with a categorical comparison theorem which isolates the additional
Van Kampen condition.  Three requirements must be kept separate: injectivity
on vertex groups, injectivity on edge groups, and injectivity on the coset
sets describing their incidence.  A small counterexample shows that the third
requirement is indispensable.

The geometric discussion is informed by the literature on incompressible and
essential surfaces in $3$-manifolds.  Nogueira and Segerman constructed
incompressible embeddings of arbitrary compact surfaces with boundary in a
genus-two handlebody \cite{NogueiraSegerman2011}.  Nogueira's later work gives
large families of meridional essential surfaces in knot exteriors
\cite{Nogueira2015,Nogueira2016,Nogueira2018,Nogueira2021}.  Those papers establish
existence by geometric and knot-theoretic constructions; the present article
addresses a different, complementary question: after suitable surface pieces
have been found, which local intersection condition guarantees that gluing
them preserves injectivity on fundamental groups?

We begin in Section~\ref{sec:guided-tour} with a guided introduction to graphs
of groups and Bass--Serre trees.  Section~\ref{sec:tholen} recalls the precise
categorical input from Tholen.  Section~\ref{sec:categorical-comparison}
formulates and proves the general adhesive-category comparison theorem.
Section~\ref{sec:amalgams} proves the group gluing criterion and recovers a
short exact sequence version for normal edge groups.  Section~\ref{sec:graphs}
treats graphs of groups and graphs of spaces.  Sections~\ref{sec:manifolds}
and \ref{sec:examples} give the $3$-manifold application and geometric
examples.

\section{A guided tour of graphs of groups}\label{sec:guided-tour}

We fix the language of Bass--Serre theory used throughout the paper, recalling
the \emph{graphs of groups}, as well as their fundamental groups, which
motivate the theorem.

\subsection{Graphs and their groups}

A graph $\Gamma$ consists of a set $V\Gamma$ of vertices, a set $E\Gamma$ of
oriented edges, an involution $e\mapsto\bar e$ with no fixed points, and maps
$o,t\colon E\Gamma\to V\Gamma$ giving the \textit{origin} and
\textit{terminus} of an edge, such that $o(\bar e)=t(e)$ and $t(\bar
e)=o(e)$. These conditions ensure that $\bar e$ is the same geometric edge as
\( e \) with the opposite orientation.  An \emph{unoriented edge} is the
set $\{e,\bar e\}$.

\begin{definition}\label{def:graph-of-groups}
A \emph{graph of groups} $\mathcal G$ over a connected graph $\Gamma$ consists
of a group $G_v$ for every vertex $v$, a group $G_e=G_{\bar e}$ for every
unoriented edge, and an injective homomorphism (the \textit{incidence map})
\begin{equation}\label{eq:edge-map}
  \alpha_e\colon G_e\longrightarrow G_{o(e)}
\end{equation}
for every oriented edge $e$. Thus, $\alpha_e$ and $\alpha_{\bar e}$ insert the
same edge group into the groups at the two endpoints. Such graphs of groups
keep track of incident pieces and their intersections: the vertex groups
record the pieces, while the edge groups record the subgroups carried by the
intersections.
\end{definition}

The simplest example is the graph with two vertices and one edge:
\begin{equation*}
  \begin{tikzcd}[column sep=huge]
    G_1 & G_e \arrow[l,tail,"\alpha_1"'] \arrow[r,tail,"\alpha_2"] & G_2.
  \end{tikzcd}
\end{equation*}
Its fundamental group is the amalgamated free product $G_1\ast_{G_e}G_2$. 

A second fundamental example has one vertex, with group $G$, and one loop.
Let $E$ be the loop group and let $\iota_0,\iota_1\colon E\to G$ be its two
injective endpoint homomorphisms.  The resulting group has the presentation
\begin{equation}
  \label{eq:loop-extension-general}
  \left\langle G,t\ \middle|\
    t^{-1}\iota_0(a)t=\iota_1(a)\text{ for every }a\in E
  \right\rangle.
\end{equation}

This is an \emph{HNN-extension} \cite{HigmanNeumannNeumann1949}; the new
generator $t$ is called the \emph{stable letter}, which records one traversal
of the loop in the underlying graph.  Equivalently, if $A,B\leq G$ and
$\varphi\colon A\to B$ is an isomorphism, the notation
\begin{equation}
  \label{eq:associated-subgroups-extension}
  G\ast_{\varphi} = \left\langle G,t\ 
                    \middle|\ t^{-1}at=\varphi(a)
                    \text{ for every }a\in A\right\rangle
\end{equation}
means that conjugation by $t$ identifies the subgroup $A$ with $B$. 

The fundamental group of a graph of groups is a common generalization of both
amalgamated free products, which glue different vertices, and HNN-extensions,
which account for loops.

More precisely, the fundamental group of a graph of groups \( \mathcal G \)
over a connected graph \( \Gamma \) is given as follows: with a choice of a
maximal subtree \( R \) of \( \Gamma \), we define \( \pi_1(\mathcal G, R) \)
to be the group generated by all the vertex groups \( G_v \) and by a
\textit{stable letter} $t_e$ for every oriented edge, subject to four kinds of
relations:
\begin{enumerate}[label=\textup{(\alph*)},leftmargin=2.5em]
  \item 
    all relations already holding inside each vertex group;
  \item 
    $t_{\bar e}=t_e^{-1}$ for every oriented edge;
  \item 
    $t_e=1$ when the underlying unoriented edge belongs to $R$;
  \item 
    for every $g\in G_e$,
    \begin{equation}
      \label{eq:graph-presentation}
      t_e^{-1}\alpha_e(g)t_e=\alpha_{\bar e}(g).
    \end{equation}
\end{enumerate}
These relations ensure that the vertex groups are glued together, adding one
stable letter for each edge outside $R$; these record loop traversals in the
quotient graph \( \Gamma/R \) (a bouquet of loops). Different choices of $R$
yield isomorphic groups, canonically so after choosing a base vertex.  We
therefore omit $R$ from our notation, writing $\pi_1(\mathcal G)$ for the
fundamental group of \( \mathcal G \), when the choice is not relevant
\cite{Serre1980,Bass1993}.

Now, let \( \mathcal G \) and \( \mathcal H \) be graphs of groups over \(
\Gamma \), and write \( \alpha_e \colon G_e \to G_{o(e)} \), \( \beta_e \colon
H_e \to H_{o(e)} \) for the incidence homomorphisms. 

\begin{definition}
  A \textit{strict morphism} \( F \colon \mathcal G \to \mathcal H \) of
  graphs of groups over \( \Gamma \) consists of a group homomorphism \( F_v
  \colon G_v \to H_v \) for each vertex \( v \), a group homomorphism \(
  F_{\bar e} = F_e \colon G_e \to H_e \) for every unoriented edge \( e \),
  such that \( \beta_e F_e = F_{o(e)} \alpha_e \) for all oriented edges \( e
  \).
\end{definition}
General morphisms of graphs of groups are equipped with additional data, with
respect to which the homomorphisms \( \beta_eF_e \) and \( F_{o(e)}\alpha_e \)
are suitably conjugate.

\subsection{The Bass--Serre tree}

The decisive geometric object is the \emph{Bass--Serre tree} $T_{\mathcal G}$
of a graph of groups \( \mathcal G \) over \( \Gamma \), the group-theoretic
analogue of the universal covering graph.  

The group $\pi_1(\mathcal G)$ acts on $T_{\mathcal G}$ by graph automorphisms
without edge-inversion, its quotient is $\Gamma$, the stabilizer of a lifted
vertex of type $v$ is a conjugate of $G_v$, and the stabilizer of a lifted
edge of type $e$ is a conjugate of $G_e$.  In a standard coset model, lifted
vertices of type $v$ are represented by left cosets $gG_v$ and lifted edges of
type $e$ by left cosets $gG_e$, with the incidence maps determined by the
stable letters in the presentation above.

Fix a lifted vertex stabilized by $G_v$ and an oriented edge $e$ with
$o(e)=v$.  The lifted edges of type $e$ with origin \( G_v \) are parametrized
by the left cosets
\begin{equation}
  \label{eq:local-cosets}
  G_v/\alpha_e(G_e).
\end{equation}
Indeed, two elements $g,g'\in G_v$ determine the same incident edge precisely
when $g^{-1}g'$ belongs to the image of the edge group.  This formula is the
reason that cosets, rather than only the groups themselves, enter the
injectivity problem.

As an example of a Bass--Serre tree, we consider the one-edge graph, for which
the model is completely explicit: we let
$P=G_1\ast_{G_e}G_2$, so
\begin{equation}
  \label{eq:one-edge-tree}
  V(T_{\mathcal G})=P/G_1\sqcup P/G_2,
    \qquad E(T_{\mathcal G})=P/G_e,
\end{equation}
and the edge $pG_e$ joins the vertices $pG_1$ and $pG_2$.  The normal form
theorem for an amalgamated free product implies that this graph is a tree.

\subsection{Graphs of spaces and folds}

A \emph{graph of spaces} over $\Gamma$ consists of a path-connected vertex
space $X_v$ for each vertex, a path-connected edge space $X_e=X_{\bar e}$ for
each unoriented edge, and attaching maps from the two ends of the cylinder
$X_e\times[0,1]$ to the corresponding vertex spaces.  The total space is the
quotient obtained by making all these attachments.  If every attaching map is
injective on fundamental groups, the Seifert-van Kampen theorem produces the
graph of groups with vertex groups $\pi_1(X_v)$, edge groups $\pi_1(X_e)$, and
edge homomorphisms induced by the attachments.

For a $3$-manifold cut along two-sided incompressible surfaces, the vertex
spaces are the complementary pieces and the edge spaces are collars of the
cutting surfaces.  The \emph{dual graph} has one vertex for each complementary
piece and one edge for each cutting surface.  The Bass--Serre tree records how
all lifts of those pieces meet in the universal cover.

Now, let \( F \colon \mathcal G \to \mathcal H \) be a strict morphism
of graphs of groups over a connected graph \( \Gamma \). It induces a
homomorphism \( \pi_1(F) \colon \pi_1(\mathcal G) \to \pi_1(\mathcal H) \) on
the fundamental groups, as well as an equivariant simplicial map \(
T_{\mathcal G} \to T_{\mathcal H} \) on the Bass--Serre trees. In particular,
we obtain left coset maps 
\begin{equation}
  \label{coset-map}
  G_v/\alpha_(G_e) \longrightarrow H_v/\beta_e(H_e) 
\end{equation}
for each oriented edge $e$ with origin $v$.

If \eqref{coset-map} is not injective, we say the map \emph{folds} two
directions together.  If every vertex and edge homomorphism is injective and
no such fold occurs, then the tree map is locally injective; which necessarily
must be globally injective.

\section{Tholen's intersection property}\label{sec:tholen}

We recall the part of the categorical theory of amalgamations needed below.
Write $\Grp$ for the category whose objects are groups and whose morphisms are
group homomorphisms. Recall that a morphism $m$ in a category is a
\emph{monomorphism} if $mf=mg$ implies $f=g$; in $\Grp$, the monomorphisms are
exactly the injective homomorphisms.

Let $\mathcal C$ be a category. The pushout of a span $B\leftarrow
A\rightarrow C$ in \( \mathcal C \), when it exists, is an object $P$ with
morphisms $B\to P$ and $C\to P$ which agree on $A$ and are universal among all
such pairs.  These two morphisms are called the \emph{pushout coprojections}.

\begin{definition}\label{def:amalgamation-properties}
A category $\mathcal C$ with pushouts has the \emph{amalgamation property} if
the pushout coprojections of every span of monomorphisms are monomorphisms as
well. \( \mathcal C \) has the \emph{strong amalgamation property} if, in
addition, every such pushout square is a pullback. The pullback clause says
categorically that the two pieces meet in the pushout only along the part
which was deliberately identified.  We use the full names throughout.

A monomorphism is \emph{regular} if it is an equalizer of two parallel
morphisms.  Thus $m\colon A\to B$ is regular when there are morphisms
$r,s\colon B\to D$ such that $A$ is, up to isomorphism, precisely the part of
$B$ on which $r$ and $s$ agree, with the usual universal property.
\end{definition}

The intersection property was developed by Ringel \cite{Ringel1972}.  Tholen's
theorem gives a sharp categorical explanation for it.

\begin{theorem}[Tholen's strong-amalgamation criterion]
\label{thm:tholen}
Let $\mathcal C$ be a cocomplete category. Then $\mathcal C$ has the strong
amalgamation property if and only if $\mathcal C$ satisfies the amalgamation
property and every monomorphism in $\mathcal C$ is regular.
\end{theorem}

This is Corollary~2(II) of \cite{Tholen1982}.  The relation with Ringel's
intersection property, and extensions using a distinguished class of
monomorphisms in a factorization system, are organized in \cite[Section~6,
especially Proposition~6.1]{KMPT1983}.

For the category of groups, this has a concrete interpretation.

\begin{proposition}\label{prop:groups-strong}
The category $\Grp$ has the strong amalgamation property. Consequently, if
$A\to B$ and $A\to C$ are injective, then the canonical homomorphisms $B\to
B\ast_A C$ and $C\to B\ast_A C$ are injective, and their images intersect
precisely in the image of $A$.
\end{proposition}

\begin{proof}
  The category $\Grp$ is well-known to be cocomplete. That every monomorphism
  in $\Grp$ is regular is also standard; see \cite[Exercise 7H(a)]{AHS90}.
  Thus, all that remains to be checked is that \( \Grp \) satisfies the
  amalgamation property; then, the result follows by Theorem~\ref{thm:tholen}.

  Given a span of group injections
  \begin{equation*}
    \begin{tikzcd}
      B & \ar[l,swap,"f"] \ar[r,"g"] H & C,
    \end{tikzcd}
  \end{equation*}
  we take \( X \) to be an infinite set with cardinality greater than that of
  \( B \) and \( C \). We consider the free actions of \( B \) and \( C \) on
  \( B \times X \) and \( C \times X \), respectively. 

  Restricting these actions to \( H \), we obtain free actions of \( H \) on
  \( B \times X \) and \( C \times X \), whose set of orbits has the same
  cardinality as \( X \). Thus, we obtain (\( H \)-equivariant) isomorphisms
  \( B \times X \cong H \times X \cong C \times X \). 

  These isomorphisms induce isomorphisms \( \mathsf{Aut}(B \times X) \cong
  \mathsf{Aut}(H \times X) \cong \mathsf{Aut}(C \times X) \) of isotropy
  groups, from which we obtain a commutative square of injective homomorphisms
  \begin{equation*}
    \begin{tikzcd}
      H \ar[d,"f",swap] \ar[r,"g"] & C \ar[d] \\
      B \ar[r] & \mathsf{Aut}(H \times X)
    \end{tikzcd}.
  \end{equation*}
  This square factors through the pushout \( B \ast_H C \) of \( f \) and \( g
  \), hence the coprojections must be injective.
\end{proof}

\begin{remark}\label{rem:tholen-role}
The normal form theorem for free products with amalgamation also proves the
amalgamation property and the pullback statement
\cite{LyndonSchupp1977,Serre1980}. The purpose of Tholen's result is to
isolate their categorical source: regularity of every monomorphism entails
that pushout squares of monomorphisms are pullbacks. It therefore identifies
pullback squares, rather than relative quotients, as the intrinsic language
for the gluing criterion below. Tholen's theorem does not by itself compare
two different pushouts; that local-to-global step is supplied by Bass--Serre
theory.

The amalgamation property of groups is also immediate consequence of
\cite[Theorem~3.3]{MacDonaldScull2009}; one easily notes an embedding of
one-object groupoids is just (the suspension of) an injective group
homomorphism.

The strong amalgamation property is closely related with two other categorical
notions: (1) extensivity controls coproducts by pullbacks, whereas strong
amalgamation controls pushouts of monomorphisms; for a recent treatment of
free extensive completions, see \cite{LucatelliNunesPrezadoVakar2025}; (2)
effective descent asks whether objects and morphisms can be reconstructed from
compatible base-change data, a different problem despite the shared role of
pullbacks; see, for example, \cite{LucatelliNunesPrezadoSousa2023}.  The
comparison is useful because it locates the present argument within
categorical exactness without treating these distinct notions as
interchangeable.
\end{remark}

\section{A category-theoretic comparison theorem}
\label{sec:categorical-comparison}

\subsection{The comparison problem}

Strong amalgamation describes a single pushout: it says that its two pieces
embed and meet in precisely the prescribed overlap.  The main theorem of this
article asks a different question: given a morphism between two spans, when is
the induced morphism between their pushouts a monomorphism?  This section
gives a general categorical answer.  We first define every term used in the
statement.

\subsection{Van Kampen pushouts as descent}

Let $v_i\colon V\to W_i$, for $i=1,2$, be a span in a category
$\mathcal C$ with pullbacks, and suppose that its pushout exists:
\begin{equation}
  \label{eq-vk-pushout}
  \begin{tikzcd}[column sep=large,row sep=large]
    V \arrow[r,"v_2"] \arrow[d,"v_1"']
      \ar[rd,very near end,"\ulcorner",phantom] & W_2 \arrow[d,"k_2"] \\
    W_1 \arrow[r,"k_1"'] & Q .
  \end{tikzcd}
\end{equation}

For a morphism $x_i\colon X_i\to W_i$, write $v_i^*X_i$ for its pullback
along $v_i$, regarded as an object over $V$.

\begin{definition}\label{def:gluing-data}
The \emph{category of gluing data} for the span $W_1\leftarrow V\rightarrow
W_2$, which we denote by \( \operatorname{Glue}(W_1 \leftarrow V \rightarrow
W_2) \), is given as follows:
\begin{enumerate}[label=\textup{(\roman*)},leftmargin=2.5em]
  \item 
    An object is a \textit{gluing datum}, which consists of a pair of
    morphisms $x_i\colon X_i\to W_i$, together with an isomorphism \(
    \theta\colon v_1^*X_1\xrightarrow{\ \cong\ }v_2^*X_2 \) over \( V \). This
    data may be depicted as in the following diagram
    \begin{equation}
      \label{eq:gluing-data}
      \begin{tikzcd}[row sep=large]
        X_1 \ar[d,swap,"x_1"] 
          & v_1^*X_1 \ar[l]
                     \ar[rd,"v_1^*(x_1)" description]
                     \ar[rr,"\theta"]
          && v_2^*X_2 \ar[r]
                      \ar[ld,"v_2^*(x_2)" description]
          & X_2 \ar[d,"x_2"]  \\
        W_1 \ar[rr,swap,"v_1"]
          && Q 
          && W_2 \ar[ll,"v_2"]
      \end{tikzcd}
    \end{equation}
    where the squares are pullbacks and the triangle commutes.

    This means that a gluing datum is a pair of local pieces whose
    restrictions to the overlap are isomorphic.
  \item 
    A morphism of gluing data is a pair $f_i\colon X_i\to Y_i$ over $W_i$
    whose two pullbacks to $V$ commute with the given isomorphisms. In other
    words, a map of gluing data is a compatible pair of local maps.
\end{enumerate}

The pullback functor
\begin{equation}
  \label{eq:descent-functor}
    D_Q\colon \mathcal C/Q\longrightarrow
    \operatorname{Glue}(W_1\leftarrow V\rightarrow W_2)
\end{equation}
sends an object $X\to Q$ of the slice category $\mathcal C/Q$ to its
pullbacks along $v_1$ and $v_2$.  Here, the \emph{slice category} $\mathcal
C/Q$ has morphisms to $Q$ as objects and commuting triangles over $Q$ as
morphisms.  The two further pullbacks to $V$ are canonically isomorphic
because $k_1v_1=k_2v_2$.

If \( \mathcal C \) has enough pushouts, we spell out how gluing data
\eqref{eq:gluing-data} recovers a global object. This assignment will define a
functor \( G_Q \) which is left adjoint to \( D_Q \). We assume that, for all
gluing data as in \eqref{eq:gluing-data}, the pushout
\begin{equation*}
  \begin{tikzcd}
    v_1^*X_1 \ar[d,swap,"x_1"] \ar[r,"\theta"] 
      & v_2^*X_2 \ar[r] & X_2 \ar[d] \\
    X_1 \ar[rr] && P
  \end{tikzcd}
\end{equation*}
exists. Then, the universal property of the pushout \eqref{eq-vk-pushout}
induces a morphism \( \eta \colon P \to Q \); this morphism is the value of \(
G_Q \) at the given gluing data \eqref{eq:gluing-data}, and the unit/counit
maps are obtained via the universal properties of pullbacks/pushouts,
respectively.

The pushout \eqref{eq-vk-pushout} is a \emph{Van Kampen pushout} if $D_Q$ is
an equivalence of categories; so that such a left adjoint \( G_Q \)
necessarily exists, implying the existence of pushouts for all gluing data
\eqref{eq:gluing-data}. Thus, every object and every morphism over $Q$ can be
reconstructed, uniquely up to canonical isomorphism, from compatible data over
the two pieces.  This is the descent meaning of the Van Kampen condition.
\end{definition}

The definition above is equivalent to the usual cube formulation of a Van
Kampen square; see \cite[Proposition 2.6]{LackSobocinski2005}
\cite{GarnerLack2012}.  It also explains why the condition compares pushouts:
it controls not only the intersection of two subobjects but all objects and
morphisms obtained by gluing along that intersection.

\begin{lemma}[Local detection of monomorphisms]
\label{lem:van-kampen-detects-monos}
Suppose that the displayed pushout is a Van Kampen pushout.  Let
\[
f\colon (X\to Q)\longrightarrow (Y\to Q)
\]
be a morphism in the slice category $\mathcal C/Q$.  If the two pullbacks
\[
f_i\colon X\times_QW_i\longrightarrow Y\times_QW_i,
\qquad i=1,2,
\]
are monomorphisms, then the underlying morphism $f\colon X\to Y$ is a
monomorphism in $\mathcal C$.
\end{lemma}

\begin{proof}
The morphism $D_Q(f)$ is monic in the category of gluing data.  Indeed, a
morphism in that category is a compatible pair, so componentwise monicity of
$f_1$ and $f_2$ gives left cancellation.  Since $D_Q$ is an equivalence, it
reflects monomorphisms; hence $f$ is monic in the slice $\mathcal C/Q$.

We finally pass from the slice to $\mathcal C$.  Let $r,s\colon Z\to X$ satisfy
$fr=fs$.  Give $Z$ the structure morphism obtained by composing the common
map $fr=fs\colon Z\to Y$ with $Y\to Q$.  Then $r$ and $s$ are morphisms in
$\mathcal C/Q$, so monicity in the slice gives $r=s$.  Thus the underlying
morphism $f$ is monic in $\mathcal C$.
\end{proof}

\subsection{Adhesive categories and comparison maps}

\begin{definition}\label{def:adhesive}
A category is \emph{adhesive} if it has all pullbacks, has pushouts whenever
one leg of the span is a monomorphism, and every such pushout is a Van Kampen
pushout.  We say that a category has the \emph{injective-gluing comparison
property} if every diagram

\begin{equation*}
  \begin{tikzcd}[column sep=large,row sep=large]
    B_1 & A \arrow[l,"a_1"'] \arrow[r,"a_2"] \arrow[d,"m"]
      & B_2 \arrow[d,"q_2"] \\
    W_1 & V \arrow[l,"v_1"] \arrow[r,"v_2"']
      & W_2
    \arrow[from=1-1,to=2-1,"q_1"']
  \end{tikzcd}
\end{equation*}
in which $v_1,v_2,q_1,q_2$ are monomorphisms and both component squares are
pullbacks induces a monomorphism
\begin{equation}
  \label{eq:categorical-comparison}
  B_1\sqcup_A B_2\longrightarrow W_1\sqcup_V W_2 .
\end{equation}

A commutative square which is a pullback is also called \emph{cartesian}.
Thus the hypothesis says that the morphism between the two spans is
cartesian at both pieces.
\end{definition}

The next theorem is the promised categorical generalization of the shape of
our group-theoretic result.

\begin{theorem}[Van Kampen comparison theorem]
\label{thm:adhesive-comparison}
Every adhesive category has the injective-gluing comparison property.
\end{theorem}

\begin{proof}
Since each component square in Definition~\ref{def:adhesive} is a pullback,
the morphisms $a_i\colon A\to B_i$ are pullbacks of the monomorphisms
$v_i\colon V\to W_i$ and are therefore monomorphisms.  Thus the pushouts
$P=B_1\sqcup_A B_2$ and $Q=W_1\sqcup_V W_2$ exist.  Denote the induced
morphism by $\eta\colon P\to Q$.  The same pullback squares give canonical
isomorphisms over $V$

\begin{equation}
  \label{eq:categorical-overlap}
  v_1^*B_1\cong A\cong v_2^*B_2.
\end{equation}

Consequently, the morphisms $q_i\colon B_i\to W_i$, together with the
composite of these, form an object of gluing data over \( Q \). We denote by
\( \eta \colon P \to Q \) its gluing, as the value of \( G_Q \) at this gluing
data. Our goal is prove that \( \eta \) is a monomorphism.

The terminal gluing datum is formed by the identity morphisms $W_i\to W_i$ and
their common restriction $V\to V$.  The pair $(q_1,q_2)$ defines a morphism
\begin{equation}
  \label{eq:local-monomorphism}
  \mathcal B\longrightarrow \mathbf 1
\end{equation}
to this terminal datum.  Its components are the monomorphisms $q_1$ and
$q_2$.  Equivalently, the two pullbacks of the slice morphism
\[
(P\xrightarrow{\eta}Q)\longrightarrow(Q\xrightarrow{\id}Q)
\]
are monomorphisms.  Lemma~\ref{lem:van-kampen-detects-monos} now shows that
its underlying morphism $\eta\colon P\to Q$ is a monomorphism in
$\mathcal C$.
\end{proof}

\subsection{Geometric and combinatorial examples}

\begin{example}[Sets and unions]\label{ex:sets-adhesive}
The category of sets is adhesive.  Theorem~\ref{thm:adhesive-comparison} then
says the following familiar fact.  Suppose $V$ is identified with subsets of
$W_1$ and $W_2$, and $B_i\subseteq W_i$ meet $V$ in the same subset $A$.
Then the map from the union of the $B_i$ along $A$ to the union of the $W_i$
along $V$ is injective.  The pullback hypothesis is exactly the assertion
$B_i\cap V=A$; without it, two points can be identified accidentally in the
larger union.
\end{example}

\begin{example}[Quivers and simplicial sets]\label{ex:presheaf-adhesive}
A \emph{quiver}, also called a directed multigraph, consists of a set of
vertices, a set of arrows, and source and target maps from arrows to vertices.
Quivers form a presheaf category.  So do simplicial sets, which encode
vertices, edges, triangles, and higher-dimensional simplices together with
their face and degeneracy maps.  Every presheaf category is a Grothendieck
topos, and every Grothendieck topos is adhesive
\cite{LackSobocinski2005}.  Since limits and colimits in a presheaf category
are computed at each component, the theorem says that a cartesian, componentwise
injection of two gluing diagrams produces a componentwise injection after gluing.
For simplicial sets, geometric realization turns the resulting monomorphism
into the familiar inclusion of a simplicial subspace.  This gives a
combinatorial-geometric instance of the same principle studied for groups
below.
\end{example}

\begin{remark}\label{rem:adhesive-versus-tholen}
Adhesivity is stronger than the one-pushout intersection statement furnished
by strong amalgamation.  Theorem~\ref{thm:adhesive-comparison} uses the full
Van Kampen descent equivalence to detect a monomorphism from its two local
restrictions.  For groups, Proposition~\ref{prop:groups-strong} supplies
strong amalgamation, while the missing comparison step is supplied directly
by normal forms or by Bass--Serre trees in Theorem~\ref{thm:main-amalgam}.
\end{remark}

\section{Morphisms of amalgamated products}\label{sec:amalgams}

We begin with an elementary characterization, which will translate pullback
squares into the no-fold condition used on Bass--Serre trees.

For homomorphisms $q\colon B\to W$ and $v\colon V\to W$, their pullback in
$\Grp$ is the subgroup
\begin{equation}
  \label{eq:group-pullback}
  B\times_W V=\{(b,x)\in B\times V\mid q(b)=v(x)\}
\end{equation}
of the direct product.  A commutative square with upper-left group $A$ is a
pullback precisely when the natural homomorphism
$A\to B\times_WV$ is an isomorphism.  When all maps are injective, this says
that the copy of $B$ and the copy of $V$ inside $W$ intersect in exactly the
copy of $A$.

\begin{lemma}\label{lem:pullback-cosets}
Consider a commutative square of injective homomorphisms

\begin{equation*}
  \begin{tikzcd}[column sep=large,row sep=large]
    A \arrow[r,"a",tail] \arrow[d,"m"',tail] & B \arrow[d,"q",tail] \\
    V \arrow[r,"v"',tail] & W .
  \end{tikzcd}
\end{equation*}

The following conditions are equivalent.

\begin{enumerate}[label=\textup{(\roman*)},leftmargin=2.5em]
\item The square is a pullback.
\item Under the indicated embeddings, $q(B)\cap v(V)=q(a(A))$ in $W$.
\item The map of left-coset sets $B/a(A)\to W/v(V)$ given by
$b a(A)\mapsto q(b)v(V)$ is injective.
\end{enumerate}
\end{lemma}

\begin{proof}
Conditions (i) and (ii) are the subgroup interpretation of the pullback.  For
(ii)$\Leftrightarrow$(iii), two cosets $b a(A)$ and $b' a(A)$ have the same
image precisely when $q(b'^{-1}b)$ lies in $v(V)$.  By (ii), this is equivalent
to $b'^{-1}b\in a(A)$.
\end{proof}

We now state the main theorem invariantly.

\begin{theorem}\label{thm:main-amalgam}
For $i=1,2$, let
\begin{equation*}
  \begin{tikzcd}[column sep=large,row sep=large]
    A \arrow[r,"a_i",tail] \arrow[d,"m"',tail] & B_i \arrow[d,"q_i",tail] \\
    V \arrow[r,"v_i"',tail] & W_i
  \end{tikzcd}
\end{equation*}
be a commutative pullback square of injective homomorphisms $\Grp$.  Then the
homomorphism induced by universal property,
\begin{equation}
  \label{eq:eta}
  \eta\colon B_1\ast_A B_2\longrightarrow W_1\ast_V W_2,
\end{equation}
is injective.
\end{theorem}

\begin{proof}
  Write $P=B_1\ast_A B_2$ and $Q=W_1\ast_V W_2$.  By
  Proposition~\ref{prop:groups-strong}, all four coprojections into $P$ and
  $Q$ are injective, and both defining pushout squares are pullbacks.  In
  particular, inside the amalgams one has $B_1\cap B_2=A$ and $W_1\cap W_2=V$.
  These are exactly the edge-stabilizer identities used in the coset models
  below.

  Let $T_P$ and $T_Q$ be the Bass--Serre trees of the two amalgamated
  products.  Their vertices and edges may be written as
  \begin{align}
    \label{eq:trees}
     V(T_P)&=P/B_1\sqcup P/B_2, & E(T_P)&=P/A, \notag\\
     V(T_Q)&=Q/W_1\sqcup Q/W_2, & E(T_Q)&=Q/V.
  \end{align}
  The endpoints of the edge $pA$ are $pB_1$ and $pB_2$, and similarly for
  $T_Q$. Therefore $\eta$ induces an equivariant simplicial map
  \begin{equation}
    \label{eq:tree-map}
    \Phi\colon T_P\longrightarrow T_Q,
    \qquad
    pB_i\longmapsto \eta(p)W_i,
    \quad
    pA\longmapsto \eta(p)V.
  \end{equation}

  The edges incident at the vertex $pB_i$ are parametrized by $B_i/a_i(A)$.
  On this star, $\Phi$ is the translate of the map
  \begin{equation}
    \label{eq:star-map}
    B_i/a_i(A)\longrightarrow W_i/v_i(V)
  \end{equation}
  induced by $q_i$.  Lemma~\ref{lem:pullback-cosets} shows that this map is
  injective; thus, $\Phi$ is locally injective, and so globally injective. 

  Finally, let $g\in\ker\eta$.  Equivariance gives $\Phi(gx) = \eta(g)\Phi(x)
  = \Phi(x)$ for every $x\in T_P$.  Since $\Phi$ is injective, $g$ fixes every
  vertex of $T_P$, in particular the vertex $B_1$.  Thus $g\in B_1$.  But the
  restriction of $\eta$ to $B_1$ is the composite $B_1\xrightarrow{q_1}W_1\to
  Q$, whose two factors are injective by hypothesis and
  Proposition~\ref{prop:groups-strong}.  Therefore $g=1$.
\end{proof}

\begin{remark}
  \label{rem:normal-form}
  Equivalently, one may argue with normal forms.  A reduced word in $B_1\ast_A
  B_2$ alternates between letters in $B_i\setminus a_i(A)$.  The pullback
  condition says exactly that their images lie in $W_i\setminus v_i(V)$, so
  the image word remains reduced.  The proof above is the geometric version of
  this argument; it is better suited to the extension to graphs of groups.
\end{remark}

The pullback hypothesis cannot be discarded.

\begin{example}
  \label{ex:failure}
  Let $A=1$ be the trivial group, let
  $B_1=B_2=\mathbb Z$ be infinite cyclic groups, and let
  $V=W_1=W_2=\mathbb Z$, with $V\to W_i$ and $B_i\to W_i$ the identity maps.
  Every homomorphism in the two commutative squares is injective, but neither
  square is a pullback.  The induced map is
  \begin{equation}
    \label{eq:failure}
    \mathbb Z\ast\mathbb Z\longrightarrow
    \mathbb Z\ast_{\mathbb Z}\mathbb Z\cong\mathbb Z,
  \end{equation}
  and it identifies the two free generators. Topologically, this is a map of
  graphs of spaces which is injective on every vertex and edge group but folds
  the two directions at each vertex.
\end{example}

The criterion is sufficient, but it is not a necessary condition for the
induced group homomorphism to be injective.  It is, however, exactly the
condition that the canonical map of Bass--Serre trees be locally injective.

\begin{example}\label{ex:not-necessary}
Let $A=1$, let $B_1=B_2=\mathbb Z$, and let $V=W_1=\langle a\rangle\cong
\mathbb Z$.  Put $W_2=F(a,b)$, the free group on the two generators $a$ and
$b$; map $V$ to $\langle a\rangle\leq W_2$, map
$B_1$ isomorphically to $W_1$, and map $B_2$ isomorphically to
$\langle b\rangle\leq W_2$.  The first vertex square is not a pullback, yet
the induced map
\begin{equation}
  \label{eq:not-necessary}
  B_1\ast B_2\longrightarrow W_1\ast_V W_2\cong F(a,b)
\end{equation}
is an isomorphism.  Thus a fold in the particular tree model can be harmless
at the level of fundamental groups.  The merit of the pullback hypothesis is
that it is local, symmetric, and immediately checkable.
\end{example}

\subsection{The normal-subgroup and exact-sequence criterion}

The draft form of the result is particularly natural when the edge groups are
normal in the vertex groups.  In that case, the pullback condition can be
checked on the quotient groups.

\begin{corollary}\label{cor:short-exact}
  For each $i=1,2$, suppose there is a map of short exact sequences:
  \begin{equation*}
    \begin{tikzcd}[column sep=small]
      1 \arrow[r] & A \arrow[r,"a_i",tail] \arrow[d,"m"',tail]
        & B_i \arrow[r,"p_i",two heads] \arrow[d,"q_i"]
        & C_i \arrow[r] \arrow[d,"n_i",tail] & 1 \\
      1 \arrow[r] & V \arrow[r,"v_i"',tail]
        & W_i \arrow[r,"r_i"',two heads]
        & X_i \arrow[r] & 1 .
    \end{tikzcd}
  \end{equation*}
  If $m$ and $n_i$ are injective, then $q_i$ is injective, the left-hand
  square is a pullback, and the induced homomorphism $B_1\ast_A B_2\to
  W_1\ast_V W_2$ is injective.
  \end{corollary}

\begin{proof}
  Injectivity of \( q_i \) follows by the four-lemma, since \( m \) and \( n_i
  \) are injective.

  If $q_i(b)$ lies in $v_i(V)$, then $n_i(p_i(b))=1$, hence $p_i(b)=1$ and
  $b\in a_i(A)$. Now, Lemma~\ref{lem:pullback-cosets} confirms that the
  left-hand square is a pullback, so the conclusion follows from
  Theorem~\ref{thm:main-amalgam}.
\end{proof}

There is also a proof of Corollary~\ref{cor:short-exact} which stays entirely
within the exact-sequence calculation envisioned in the normal-subgroup case:
the common image of $A$ is normal in $B_1\ast_A B_2$, and its quotient is
$C_1\ast C_2$. In other words, we have an exact sequence
\begin{equation}
  \label{eq:source-exact}
  1\longrightarrow A\longrightarrow B_1\ast_A B_2
    \longrightarrow C_1\ast C_2\longrightarrow 1,
\end{equation}
and likewise, $V\to W_1\ast_VW_2\to X_1\ast X_2$ is short exact.  The map $n_1\ast
n_2$ factors as
\begin{equation}
  \label{eq:free-product-monos}
    C_1\ast C_2\longrightarrow X_1\ast C_2
    \longrightarrow X_1\ast X_2,
\end{equation}
a composite of pushouts of monomorphisms. Thus, \( n_1 \ast n_2 \) is a
monomorphism by Proposition~\ref{prop:groups-strong}, and injectivity of \(
B_1 \ast_A B_2 \to W_1 \ast_V W_2 \) now follows by the four-lemma. 

While this argument is straightforward, it comes with a limitation in our
setting: it requires normal edge groups.  For a surface with boundary, the
subgroup carried by a boundary component is generally not normal in the
surface group, and a relative homotopy set $\pi_1(S_i,C)$ is not in general a
quotient group. The pullback formulation avoids this issue.

\section{Graphs of groups and graphs of spaces}\label{sec:graphs}

Theorem~\ref{thm:main-amalgam} is the one-edge case of a local criterion for
morphisms of graphs of groups.  We state a convenient version over a fixed
connected graph.  The more general version, allowing a map between the
underlying graphs, uses the same no-fold condition.

Let $\mathcal G$ and $\mathcal H$ be graphs of groups over a connected graph
$\Gamma$, and let \( F \colon \mathcal G \to \mathcal H \) be a strict
morphisms over \( \Gamma \). For an oriented edge $e$ with origin $v$, write
$\alpha_e\colon G_e\to G_v$ and $\beta_e\colon H_e\to H_v$ for the incidence
maps.

\begin{definition}\label{def:locally-pullback}
  We say a strict morphism $F \colon \mathcal G \to \mathcal H$ is
  \emph{locally pullback} if every vertex and edge homomorphism is injective
  and, for every incidence $e \to v$, the square 
  \begin{equation*}
    \begin{tikzcd}[column sep=large,row sep=large]
      G_e \arrow[r,"\alpha_e",tail] \arrow[d,"F_e"',tail]
        & G_v \arrow[d,"F_v",tail] \\
      H_e \arrow[r,"\beta_e"',tail]
        & H_v
    \end{tikzcd}
  \end{equation*}
  is a pullback.
\end{definition}

By Lemma~\ref{lem:pullback-cosets}, the last condition is equivalent to
injectivity of the coset map
\begin{equation}\label{eq:graph-coset-map}
G_v/\alpha_e(G_e)\longrightarrow H_v/\beta_e(H_e),
\end{equation}
thus, it says that the induced map on Bass--Serre trees is locally, and
therefore globally, injective.

\begin{theorem}[Local-to-global criterion]\label{thm:graphs-groups}
  A strict locally pullback morphism of connected graphs of groups \( F \colon
  \mathcal G \to \mathcal H \) over \( \Gamma \) induces an injective
  homomorphism
  \begin{equation}\label{eq:graph-pi1}
    \pi_1(\mathcal G)\longrightarrow\pi_1(\mathcal H).
  \end{equation}
\end{theorem}

\begin{proof}
  \( F \) induces an equivariant simplicial map between the Bass--Serre
  trees.  At a lift of the vertex $v$, the maps on the parts of the star
  indexed by an incident edge $e$ are the maps of coset sets
  $G_v/\alpha_e(G_e) \to H_v/\beta_e(H_e)$.  The pullback hypotheses make all
  these maps injective.  Hence the map of trees is locally injective, and
  therefore globally injective.

  If an element lies in the kernel of \eqref{eq:graph-pi1}, equivariance and
  injectivity of the tree map imply that it fixes the source tree.  It
  therefore lies in a vertex stabilizer.  The homomorphism on that vertex
  group is the composite of the injective map $F_v$ with the canonical
  injection $H_v\to\pi_1(\mathcal H)$, so the element is trivial.
\end{proof}

\begin{remark}\label{rem:wilton}
  In the language of group pairs---a group equipped with a specified family of
  subgroups---injectivity of the vertex maps together with injectivity on the
  incident coset sets is Wilton's notion of an essential morphism.
  Theorem~\ref{thm:graphs-groups} is therefore the standard local-to-global
  criterion for essential morphisms of graphs of groups; compare
  \cite[Proposition~1.7]{Wilton2018}.  The contribution of the pullback
  language is to identify the no-fold condition with the intersection square
  singled out by Tholen's categorical theory.  Since the underlying graph may
  contain loops, Theorem~\ref{thm:graphs-groups} includes HNN-extensions,
  as well as iterated amalgamated free products.
\end{remark}

We immediately obtain a topological version.  We use graphs of spaces in the
sense of Scott and Wall \cite{ScottWall1979}, with all vertex and edge spaces
path connected and all attaching maps $\pi_1$-injective.

\begin{corollary}\label{cor:graphs-spaces}
Let $Y\to X$ be a morphism of connected graphs of spaces over the same graph.
Assume that all maps on vertex and edge spaces are $\pi_1$-injective.  If, for
every incidence of an edge space with a vertex space, the induced square of
fundamental groups is a pullback, then $\pi_1(Y)\to\pi_1(X)$ is injective.
\end{corollary}

\begin{proof}
Apply Theorem~\ref{thm:graphs-groups} to the associated graphs of fundamental
groups.  The graph-of-spaces form of van Kampen's theorem identifies their
fundamental groups with $\pi_1(Y)$ and $\pi_1(X)$.
\end{proof}

When the dual graphs differ, we assume that the local map on the star of each
lifted vertex is injective. This requires the pullback condition at each
incidence and, at each source vertex, disjoint images in the target coset set
for distinct incidences mapping to the same oriented edge.

\section{Immersed surfaces in split 3-manifolds}\label{sec:manifolds}

We now specialize to the motivating geometric setting.  All spaces are
assumed path connected, and base points and connecting paths are chosen once
and for all.  We write subgroup intersections after transporting groups along
these paths.  Equivalently, every statement can be formulated with fundamental
groupoids, thereby avoiding choices.

Let $M=P_1\cup_F P_2$, where $F$ is a connected, two-sided, properly embedded,
separating surface and the inclusions $F\hookrightarrow P_i$ are
$\pi_1$-injective.  Let $S=S_1\cup_C S_2$, where $C$ and the $S_i$ are
connected and $C\hookrightarrow S_i$ is $\pi_1$-injective.  Consider a map
$f\colon S\to M$ such that $f(S_i)\subseteq P_i$ and $f(C)\subseteq F$.

\begin{definition}\label{def:clean}
The restriction $f_i\colon(S_i,C)\to(P_i,F)$ is
\emph{$F$-clean on fundamental groups} if $f_i$ and $f_i|_C$ are
$\pi_1$-injective and

\begin{equation}\label{eq:clean}
f_{i*}(\pi_1(S_i))\cap \pi_1(F)
= (f_i|_C)_*(\pi_1(C))
\qquad\text{inside }\pi_1(P_i).
\end{equation}
\end{definition}

An element of the left-hand side which is not in the right-hand side is an
\emph{accidental $F$-element}.  In a finite-volume hyperbolic $3$-manifold, a
nontrivial element represented in a cusp torus is called \emph{parabolic}, so
the same phenomenon is also called an accidental parabolic.

\begin{theorem}[Gluing $\pi_1$-injective surfaces]\label{thm:surface-gluing}
In the situation above, if both maps
$f_i\colon(S_i,C)\to(P_i,F)$ are $F$-clean on fundamental groups, then
\begin{equation}\label{eq:surface-injection}
f_*\colon\pi_1(S)\longrightarrow\pi_1(M)
\end{equation}
is injective.
\end{theorem}

\begin{proof}
Van Kampen's theorem gives pushout descriptions
\begin{equation*}
  \label{eq:vankampen}
  \pi_1(S)\cong\pi_1(S_1)\ast_{\pi_1(C)}\pi_1(S_2),
  \qquad
  \pi_1(M)\cong\pi_1(P_1)\ast_{\pi_1(F)}\pi_1(P_2).
\end{equation*}
The two intersection identities \eqref{eq:clean} say, by
Lemma~\ref{lem:pullback-cosets}, that the vertex squares are pullbacks.  Apply
Theorem~\ref{thm:main-amalgam}.
\end{proof}

\begin{corollary}\label{cor:immersed}
Let $f\colon S\looparrowright M$ be a proper immersion transverse to $F$, and
suppose for simplicity that $C=f^{-1}(F)$ is connected and separating, with
$S\setminus C$ having the two components $S_1\setminus C$ and
$S_2\setminus C$.  If $C\to S_i$, $F\to P_i$, $S_i\to P_i$, and $C\to F$
are $\pi_1$-injective and there are no accidental $F$-elements, then $f$ is
$\pi_1$-injective.
\end{corollary}

Here an \emph{immersion} is a map which is locally an embedding, \emph{proper}
means that inverse images of compact sets are compact (with boundary mapped
to boundary in the present manifold setting), and \emph{transverse to $F$}
means that the surface meets $F$ without tangency.  Transversality makes
$f^{-1}(F)$ a properly embedded $1$-manifold in $S$.

As we noted, Corollary~\ref{cor:graphs-spaces} gives the corresponding
statement over the dual graph, if $f^{-1}(F)$ has several components.

\begin{remark}\label{rem:essential}
For an immersed surface it is safest to state the conclusion as
$\pi_1$-injectivity.  If ``essential'' is defined to mean a
$\pi_1$-injective map, Corollary~\ref{cor:immersed} says precisely that $S$ is
essential.  For properly embedded two-sided surfaces in orientable irreducible
3-manifolds, where \emph{irreducible} means that every embedded $2$-sphere
bounds a $3$-ball, the Loop Theorem relates incompressibility to
$\pi_1$-injectivity \cite[Chapter~6]{Hempel1976}; boundary-incompressibility
and exclusion of boundary-parallel components are additional conditions.  None
of these conventions makes the clean-intersection condition automatic for an
arbitrary immersion.
\end{remark}

\begin{remark}\label{rem:irreducible}
Irreducibility of $P_1$ and $P_2$ is not used in
Theorem~\ref{thm:surface-gluing}.  It may be useful for verifying
incompressibility of embedded pieces by geometric arguments, but it does not
replace \eqref{eq:clean}.  This is the precise point at which a naïve appeal
to Dehn's Lemma or to the Loop Theorem is insufficient in the immersed
setting.  Dehn's Lemma turns a null-homotopic embedded simple closed curve on
the boundary of a $3$-manifold into the boundary of an embedded disk; the Loop
Theorem gives a related embedded compression disk when a boundary surface
fails to inject on fundamental groups.  Neither theorem controls the
intersection of a surface subgroup with the subgroup carried by $F$.
\end{remark}

\section{Geometric examples}\label{sec:examples}

The pullback condition is both checkable and familiar in geometric topology,
which we illustrate with five families of examples. We highlight that, in each
case, the conclusion is conditional on a clean-intersection identity, not just
local injectivity of the pieces.

\subsection{Doubles along incompressible boundary}

Let $P$ be a compact 3-manifold and let $F\subseteq \partial P$ be a
$\pi_1$-injective connected component.  Let $T$ be a compact surface,
let $C\subseteq\partial T$ be a connected component, and
$g\colon(T,C)\to(P,F)$ a $\pi_1$-injective map of pairs satisfying

\begin{equation}\label{eq:double-clean}
g_*(\pi_1T)\cap\pi_1F=g_*(\pi_1C)
\qquad\text{inside }\pi_1P.
\end{equation}

Form the doubles
\begin{equation}\label{eq:doubles}
\Dbl_C(T)=T\cup_C T,
\qquad
\Dbl_F(P)=P\cup_F P.
\end{equation}
Theorem~\ref{thm:surface-gluing} gives an injection
$\pi_1(\Dbl_C(T))\hookrightarrow\pi_1(\Dbl_F(P))$.

\subsection{Gluing across an incompressible torus}

Let $M=P_1\cup_F P_2$ with $F$ an incompressible torus.  Suppose
$S_i\to P_i$ is a $\pi_1$-injective immersed surface with a distinguished
boundary component $C_i$ mapping to a primitive slope on $F$.  A \emph{slope}
is an unoriented isotopy class of essential simple closed curves on the torus;
it is \emph{primitive} when it represents a primitive element of
$\pi_1(F)\cong\mathbb Z^2$.  After choosing the two slopes to agree, glue
$C_1$ to $C_2$.  If each $S_i$ is \emph{peripherally clean}, meaning
\begin{equation}\label{eq:peripheral-clean}
\pi_1(S_i)\cap\pi_1(F)=\pi_1(C_i)
\qquad\text{inside }\pi_1(P_i),
\end{equation}
then the resulting immersed surface is $\pi_1$-injective in $M$.

\subsection{Horizontal surfaces in graph manifolds}

An orientable \emph{Seifert-fibered $3$-manifold} is a $3$-manifold decomposed
into circles, locally modeled on the standard fibered solid torus.  A
\emph{graph manifold} is a compact $3$-manifold whose canonical torus pieces
are Seifert-fibered.  More precisely, one cuts along the incompressible tori
of the JSJ decomposition \cite{JacoShalen1979,Johannson1979}; let the $P_v$ be
the resulting Seifert-fibered pieces and let the edge spaces be the
decomposition tori.

A properly immersed surface in a Seifert-fibered piece is \emph{horizontal}
when it is transverse to the circle fibers.  Choose \( \pi_1 \)-injective
horizontal surfaces in the pieces.  Assume that every chosen boundary
component is peripherally clean: the corresponding surface subgroup meets the
relevant boundary-torus subgroup in exactly the cyclic subgroup carried by
that boundary component.  When the boundary slopes on adjacent pieces agree
under chosen identifications, the surfaces glue to a morphism of graphs of
spaces satisfying the local pullback conditions.
Corollary~\ref{cor:graphs-spaces} then proves that the resulting immersed
horizontal surface is $\pi_1$-injective.

This is the local algebra underlying familiar constructions of horizontal
surfaces in graph manifolds.  For the geometry, separability, and virtual
embedding of such surfaces, see Rubinstein and Wang \cite{RubinsteinWang1998},
Neumann \cite{Neumann2001}, and Wang and Yu \cite{WangYu1997}.  Our criterion
does not address separability; it isolates only the local-to-global
$\pi_1$-injectivity step.

\subsection{Satellite knot exteriors}

A \emph{satellite knot} is a knot lying essentially in a knotted solid torus
but not isotopic to its core.  Its exterior contains an incompressible
\emph{companion torus} $F$ and decomposes as $P_1\cup_F P_2$.  One piece is the
exterior of the pattern inside a solid torus; the other is the exterior of the
companion knot.  Let $S_i\to P_i$ be $\pi_1$-injective immersed surfaces with
boundary curves of the same slope on $F$.  Provided the pieces have no
\(F\)-accidental elements, gluing matching boundary components produces a
$\pi_1$-injective immersed surface in the satellite exterior.  This example is
formally identical to the preceding torus gluing, but the two vertex pieces
have different geometric roles.  Constructions of essential meridional and
longitudinal surfaces in knot exteriors, such as
\cite{Nogueira2015,Nogueira2016,Nogueira2018,Nogueira2021,Nogueira2025},
provide a natural source of pieces to which the clean-intersection test can be
applied.

\subsection{A graph-of-spaces viewpoint}

The same argument is not restricted to manifolds.  Suppose a nonpositively
curved graph of spaces is assembled from \( \pi_1 \)-injections of locally
convex vertex and edge spaces.  Local convexity means that a geodesic segment
which is sufficiently short and whose endpoints lie in the subspace remains in
that subspace.  An \emph{elevation} of an edge space is a chosen lift of that
edge space to a covering space.  Let a second graph of spaces map to the first
by local isometries on all pieces.  If distinct elevations of incident edge
spaces are not folded together, then the induced squares of stabilizer groups are
pullbacks.  The total map is therefore $\pi_1$-injective by
Corollary~\ref{cor:graphs-spaces}.  In the universal covers, this is simply
the assertion that a locally injective map between the underlying trees of
convex pieces is globally injective.

\section{Concluding perspective}

The main point can be summarized in one sentence: injectivity on pieces glues
when the maps are also injective on the incidence data.  For a single
amalgam, incidence data are cosets of the edge subgroup in each vertex group.
Injectivity on those cosets is equivalent to a pullback square, or to the
absence of accidental edge elements.  Tholen's intersection property explains
why this pullback formulation is the intrinsic categorical one, while the
Bass--Serre tree turns it into a local-to-global proof.

The categorical comparison theorem makes a second distinction precise.
Strong amalgamation guarantees clean intersection in one pushout; a Van
Kampen pushout additionally allows objects and morphisms to be detected from
their restrictions to the two pieces.  That descent property is what turns
componentwise monomorphisms into a monomorphism between pushouts in an
adhesive category.  In groups, normal forms and Bass--Serre trees provide the
corresponding detection mechanism.

The short exact sequence formulation is recovered when the edge groups are
normal, but it cannot be used for arbitrary surface pairs: relative
$\pi_1$ is not generally a group and boundary subgroups of surface groups are
rarely normal.  The graph-of-groups formulation is both more general and more
faithful to the geometry.  It also identifies exactly what must be checked in
future applications with several cutting surfaces, HNN-extensions, or a full
JSJ decomposition graph.

\section*{Statements and declarations}

\subsection*{Funding.}
This research was supported by the Centre for Mathematics of the University of
Coimbra under the Funda\c{c}\~ao para a Ci\^encia e a Tecnologia (Portuguese
Foundation for Science and Technology), through grant numbers UID/00324/2025
and UID/PRR/00324/2025.

The first author was also supported by the Deutsche Forschungsgemeinschaft
(German Research Foundation) through the project Higher-Order Monad-based
Programming and Reasoning (HOMBRe), project number 501369690, led by Sergey
Goncharov, during his postdoctoral appointment at the School of Computer
Science, University of Birmingham. 

\subsection*{Usage of generative tools.}
No generative tools were used at any development stage of this work.

\bibliographystyle{siam}

\end{document}